\documentclass[11pt,a4paper]{article}
\usepackage[T2A]{fontenc}
\usepackage[utf8]{inputenc}
\usepackage[english]{babel}
\usepackage[margin=27mm]{geometry}
\usepackage{amsmath,amssymb,amsthm,mathtools}
\usepackage{microtype}
\usepackage{longtable,array}
\usepackage[hidelinks]{hyperref}
\usepackage{csquotes}
\newtheorem{theorem}{Theorem}[section]
\newtheorem{lemma}[theorem]{Lemma}
\newtheorem{proposition}[theorem]{Proposition}

\newtheorem{remark}[theorem]{Remark}
\newcommand{\FF}{\mathbb F}
\newcommand{\SG}{\mathfrak S}
\DeclareMathOperator{\std}{std}
\DeclareMathOperator{\Sym}{Sym}
\DeclareMathOperator{\Ad}{Ad}
\DeclareMathOperator{\Span}{Span}
\DeclareMathOperator{\Ue}{U}
\DeclareMathOperator{\Laur}{Laur}
\DeclareMathOperator{\SLaur}{SLaur}
\DeclareMathOperator{\Der}{Der}
\DeclareMathOperator{\Det}{Det}
\DeclareMathOperator{\Sgn}{Sgn}

\newcommand{\SA}{\mathrm S}

\newcommand{\Mul}{\mathrm M}
\newcommand{\Vd}{\Delta}
\newcommand{\Ord}{\Psi}
\newcommand{\Diff}{\partial}
\pdfinterwordspaceon
\title{Standard identities and two-sided ideals\\ in the enveloping algebra of the Witt algebra}
\author{Alexey V. Petukhov}
\begin{document}
\maketitle
\begin{abstract}
We prove that the quotient of the enveloping algebra of the Witt algebra over a field of characteristic zero by any nonzero two-sided ideal satisfies a weak standard identity on the image of the Witt algebra. 
The result complements recent work by Pham on the ideal structure of the enveloping algebra of the Witt algebra. 
The proof relies on a recent theorem of Feigin, Kanel-Belov and Khoroshkin on submodules of symmetric powers of tensor density modules.
\end{abstract}\section{Introduction}

Let $\FF$ be a field of characteristic zero and let $W$ be the Witt algebra:
\[
 W=\Der\FF[z,z^{-1}],\qquad e_a=z^{a+1}\Diff_z,
 \qquad [e_a,e_b]=(b-a)e_{a+b},\quad a,b\in\mathbb Z .
\]
The elements $e_a$ form a basis of $W$. Let $\Ue=\Ue(W)$ denote the universal enveloping algebra of $W$, and let $\SG_n$ denote the symmetric group on $n$ letters. 
The standard polynomial of degree $n$~is
\[
 \std_n(x_1,\ldots,x_n)
 =\sum_{\sigma\in\SG_n}\Sgn(\sigma)\,x_{\sigma(1)}\cdots x_{\sigma(n)} .
\]
Let $J^\star(n)\triangleleft\Ue$ be the two-sided ideal generated by the values of $\std_n$ on $W$:
\[
 J^\star(n)=\bigl(\std_n(W,\ldots,W)\bigr)\triangleleft\Ue.
\] 
It is easy to verify that $J^\star(1)$ equals $J^\star(2)$ and equals the augmentation ideal $(W)$ of $\Ue$. 
Also $J^\star(n)\ne(0)$ for all $n\ge1$.

\begin{theorem}\label{thm:main}
Every nonzero two-sided ideal $J^{\star}$ of $\Ue$ contains $J^{\star}(n)$ for some $n\ge1$.
\end{theorem}
Since the ideals \(J^\star(n)\) are nonzero and form a descending chain, Theorem~\ref{thm:main} provides an explicit cofinal family of nonzero two-sided ideals of \(U(W)\).

It is clear that it suffices to prove the theorem for an algebraically closed field of characteristic zero. 
Theorem~\ref{thm:main} brings together two subjects: polynomial identities and the structure of two-sided ideals in enveloping algebras.

Standard polynomials occupy a distinguished place in the theory of polynomial identities. By the Amitsur--Levitzki theorem, the matrix algebra $M_m$ satisfies $\std_{2m}$ but no nonzero polynomial identity of smaller degree~\cite{AL}. 
A fundamental question in the theory of identities is the Specht problem --- the question of whether a variety is determined by a finite set of identities. 
It was solved affirmatively in characteristic zero by Kemer~\cite{Kemer}; for the situation in positive characteristic, see~\cite{Belov,Grishin}. 
In the present paper, however, we deal with \emph{weak} rather than ordinary polynomial identities: an identity is required to hold only under substitutions from a distinguished subspace of an associative algebra. 
For a survey of weak identities and their applications, see~\cite{Drensky}. In Theorem~\ref{thm:main} this distinguished subspace is the image of the Witt algebra in $\Ue/J^\star$.

The role of standard polynomials in the theory of weak identities of the Witt algebra has recently been highlighted by Dotsenko and Lopatin~\cite[Conjecture~5.3]{DotsenkoLopatin}, who conjectured that all weak identities of the pair $(A_1,W_1)$ follow from $\std_3$ under Lie substitutions. 
Here $A_1$ is the first Weyl algebra and $W_1$ is the Lie algebra of polynomial vector fields on the affine line. 

From the point of view of the structure of two-sided ideals, Theorem~\ref{thm:main} can be regarded as a manifestation of the stabilization effect discussed in~\cite{Pet26}. 
One general form of this phenomenon is the countable separation property: the existence of a countable family of nonzero elements such that every nonzero two-sided ideal contains at least one of them. 
For the enveloping algebra of the Witt algebra, Theorem~\ref{thm:main} gives a more explicit description of this phenomenon. 
The ideals $J^\star(n)$ are nonzero by Proposition~\ref{Prop:2mm2} and form a descending sequence
cofinal among all nonzero two-sided ideals of $\Ue$. 
Thus every proper quotient of $\Ue$ satisfies all weak standard identities of sufficiently large degree.

Although the Witt algebra is simple, its enveloping algebra has a rich two-sided ideal structure.
The algebra $\Ue$ is a domain, but it is neither left nor right Noetherian~\cite{SW14}, and the question of whether its two-sided ideals satisfy the ascending chain condition remains open.
In~\cite{PS20}, Petukhov and Sierra established the ascending chain condition for the two-sided ideals of the enveloping algebra of the positive Witt algebra generated by quadratic elements and conjectured that the same holds for arbitrary two-sided ideals.
An important structural restriction on the quotients of $\Ue$ was obtained by Iyudu and Sierra~\cite{IS20}, who proved that $\Ue$ has just infinite Gelfand--Kirillov dimension, that is, every proper quotient of $\Ue$ has finite Gelfand--Kirillov dimension.
The same was proved for every central quotient of the enveloping algebra of the Virasoro algebra.
Related developments include the study of idealizers and intermediate series~\cite{SS17}, homomorphisms of enveloping algebras to regular algebras~\cite{SW16}, the Poisson spectrum of symmetric algebras~\cite{PS23}, and ideals in enveloping algebras of loop and affine Kac--Moody
algebras~\cite{PS26,BS25}. 
The failure of the Noetherian property has also been established for more general Lie algebras of
derivations~\cite{BB24,Buz21}.

A further direction in the study of ideals in $\Ue$ is the extension of the orbit method from finite-dimensional solvable Lie algebras to the Witt and Virasoro algebras.
This approach, developed in~\cite{Ph25,PhT25,Ph26}, is based on a family of algebra homomorphisms, called orbit homomorphisms. 
In~\cite{Ph26}, Pham established the ascending chain condition on two-sided ideals for the images of orbit homomorphisms of both the one-sided and the full Witt algebras, and described the prime and primitive spectra of these images in the one-sided case.

Theorem~\ref{thm:main} provides a restriction on arbitrary proper quotients of $\Ue$ that may be useful in the further development of this approach. 
Related questions concerning representations of Witt-type and BMS algebras are considered in~\cite{BCCA}.

Another connection between standard identities and the ideal structure of enveloping algebras has recently appeared in the work of Pham and Tan~\cite{PhT26}, who proved the Petukhov--Sierra conjecture on the simplicity of the central quotients $\Ue(\mathrm{Vir})/(z-c)$ for $c\ne0$.
One of the key steps in their proof was suggested by P.~I.~Etingof. 
Their proof exploits the difference between the behavior of standard polynomials under the adjoint action on the associated graded algebra and on the central quotient itself. 
Thus standard identities, although used in a different way, also play a crucial role in their study of ideals in enveloping algebras. 

The principal technique used in the present paper is the reduction of questions about representations of the Witt algebra to questions about polynomials, as developed by Feigin, Kanel-Belov and Khoroshkin~\cite{FKBK}; see also~\cite{SST22} for related results on polynomial representations.
In particular, powers of Vandermonde determinants play a central role in their description of submodules of symmetric powers of tensor density modules. 
A closely related strategy, based on reducing the study of two-sided ideals to problems in commutative
algebra, was employed in~\cite{PS26} in the study of enveloping algebras of loop algebras.
In the Witt algebra case, the additional connection between Vandermonde determinants and standard
polynomials (Proposition~\ref{Prop:2mm2}) allows us to describe a descending cofinal family of nonzero
two-sided ideals directly in terms of weak identities. 


The proof splits into three steps, corresponding to Propositions~\ref{prop:ideal-extraction},~\ref{prop:cofinal}, \ref{Prop:2mm2}.
Along with $J^\star(n)$ we introduce a series of discriminant ideals $J^\star(r,q)\triangleleft\Ue$ indexed by natural parameters $r\ge1$, $q\ge0$; the key idea here is a minor modification of~\cite[Theorem~4.5]{FKBK} (see also~\cite{PS26}).
The precise definition is given in Section~\ref{sec:notation}, formula~\eqref{eq:defJ}.

\begin{proposition}\label{prop:ideal-extraction}
Every nonzero two-sided ideal $J^\star$ of $\Ue$ contains $J^\star(r,q)$ for some $r,q$.
\end{proposition}

The extraction of the highest PBW component (Section~\ref{sec:main-proof}) produces a nonzero submodule of a symmetric power. 
The theorem of Feigin, Kanel-Belov and Khoroshkin on submodules of symmetric powers of tensor densities~\cite[Theorem~4.5]{FKBK} shows that it contains a discriminant submodule.

\begin{proposition}\label{prop:cofinal}
Let $r\ge2$ and $q\ge1$. Then $J^\star(m,2)\subseteq J^\star(r,q)$ for all sufficiently large $m$.
\end{proposition}

This makes it possible to increase the degree of the discriminant ideal indefinitely while preserving the inclusion; the proof (Section~\ref{sec:cofinal}) rests on the Nagpal--Snowden theorem on
symmetric subvarieties of infinite affine space~\cite{NS} in the form in which it is reproduced in~\cite[Proposition~2.5]{PS26}; on related results on the Noetherian property of polynomial representations, see~\cite{SST22}.

\begin{proposition}\label{Prop:2mm2}
For every $m\ge1$ we have $J^\star(2m)=J^\star(m,2)$.
\end{proposition}

This identifies the ideals generated by the values of standard polynomials with the discriminant ones: the proof (Section~\ref{sec:std}) provides an explicit formula for $\std_{2m}$ in terms of a confluent determinant.

\section{Necessary notation and definitions}\label{sec:notation}

Set
\[
 \Laur_r=\FF[z_1^{\pm1},\ldots,z_r^{\pm1}],\qquad
 \SLaur_r=\Laur_r^{\SG_r},\qquad
 \Vd_r=\prod_{i<j}(z_j-z_i).
\]
For a subset $s\subseteq\{1,\ldots,m\}$ let $\Vd_s$ denote the product of the same differences over pairs from~$s$:
\[
 \Vd_s=\prod_{\substack{i<j\\ i,j\in s}}(z_j-z_i);
\]
in particular, $\Vd_{\{1,\ldots,m\}}=\Vd_m$. 
The position of the star indicates the ring: $J^{\star}$ denotes an ideal in $\Ue$, while $J_{\star}$ denotes an ideal in the polynomial ring; refining parameters are written after the star in parentheses and, if necessary, separated by a semicolon, as in $J_{\star}(r,p;m)$.

Let $\SG_\infty$ denote the group of finite permutations of the natural numbers, and let $\FF[z_1,z_2,\ldots]$ denote the direct limit of $\FF[z_1,\ldots,z_m]$ as $m\to\infty$; the group $\SG_\infty$ acts on this ring by permuting the variables. Let $\SA^r(V)$ denote the $r$-th symmetric power of a $W$-module $V$; for $V=W$ let $\SA(W)$ denote the direct sum of all such powers. 
We identify $\SA^r(W)$ with $\SLaur_r$ via
\[
 (f_1\Diff)\cdots(f_r\Diff)\longmapsto
 \frac1{r!}\sum_{\sigma\in\SG_r}
 \prod_i f_{\sigma(i)}(z_i).
\]
Let $\Sym_r:\SA^r(W)\to\Ue$ denote the PBW symmetrization map and let $\Sym:\SA(W)\to\Ue$ be the sum of these maps. 
The map $\Sym$ is an isomorphism of $W$-modules for the adjoint action, but is not an algebra homomorphism. 
For $r\ge1$, $q\ge0$ set
\begin{equation}\label{eq:defJ}
 J^\star(r,q)=\bigl(\Sym(\Vd_r^{2q}\SLaur_r)\bigr)\triangleleft\Ue .
\end{equation}
This is the series of discriminant ideals mentioned in the introduction.

Define the linear map
\[
 \Ord_r:\Laur_r\longrightarrow \Ue,\qquad
 \Ord_r\bigl(\prod_i f_i(z_i)\bigr)
 =(f_1\Diff)\cdots(f_r\Diff).
\]
For symmetric $f$ we have $\Ord_r(f)=\Sym(f)$ under the above identification. 
Let $\Mul_f$ denote the operator of multiplication by $f$ in the Laurent polynomial ring; we also denote by $\Mul_f$ the respective operator on $\SA^r(W)$ provided by the isomorphism $\SA^r(W)\cong\SLaur_r$.

Let $J_{\star}(r,p;m)$ denote the ideal in $\FF[z_1,\ldots,z_m]$ generated by the $p$-th powers of the Vandermonde determinants over $r$-element subsets:
\[
 J_{\star}(r,p;m):=\bigl(\Vd_s^p:\ s\subseteq\{1,\ldots,m\},\ |s|=r\bigr).
\]
The least $m\ge r$ for which $\Vd_m\in J_{\star}(r,p;m)$ will be denoted $\mu(p,r)$. For $r=1$ we have $\mu(p,1)=1$, since $\Vd_1=1$; for $r\ge2$ existence is proved in Lemma~\ref{lem:commutative}.

The adjoint action of \(W\) on \(U\), given by \(x\cdot_{\Ad}v=[x,v]\) for \(x\in W\), extends uniquely to an action of \(U(W)\) on \(U\). 
Let $\Span_\FF$ denote the linear span over $\FF$.


\begin{lemma}\label{lem:swap}
If $(z_i-z_{i+1})^2$ divides $f\in \Laur_r$, then $\Ord_r(f)=\Ord_r(\sigma_i f)$, where $\sigma_i=(i,i+1)$ permutes the variables. 
In particular, if $\Vd_r^2\mid f$, then $\Ord_r(\sigma f)=\Ord_r(f)$ for all $\sigma\in\SG_r$.
For $q\ge1$ and any $g\in \Laur_r$ we have $\Ord_r(\Vd_r^{2q}g)\in J^\star(r, q)$.
\end{lemma}
\begin{proof}
For a pure tensor, the difference of two orderings replaces adjacent factors by their bracket. The bracket is computed by applying $\Diff_{z_{i+1}}-\Diff_{z_i}$ to the coefficient tensor and then
substituting $z_i=z_{i+1}$. 
This description is linear in the full tensor, and the remaining positions are preserved. The square of the difference of the coordinates annihilates the result. 
Divisibility by $\Vd_r^2$ is preserved under permutations, so a sequence of adjacent transpositions
gives invariance under the whole group.

The last assertion follows by averaging over $\SG_r$.
\end{proof}

\begin{remark}[extension of scalars]\label{rem:descent}
It suffices to prove Theorem~\ref{thm:main} for an algebraically closed field. 
Indeed, let $\overline\FF$ be the algebraic closure of $\FF$ and $\overline\Ue=\Ue\otimes_\FF\overline\FF\cong\Ue(W\otimes_\FF\overline\FF)$. 
The ideal $\overline J\triangleleft\overline\Ue$ generated by $J^\star$ coincides with $J^\star\otimes_\FF\overline\FF$: the product of $J^\star\otimes_\FF\overline\FF$ with $\overline\Ue$ lies in $J^\star\otimes_\FF\overline\FF$, so the scalar extension of an ideal is
again an ideal. 
Further, $\std_n$ is multilinear, hence $J^{\star}(n)\otimes_\FF\overline\FF$ is generated by the values of $\std_n$ on $W\otimes_\FF\overline\FF$. 
If the theorem holds over $\overline\FF$, then $J^{\star}(n)\otimes_\FF\overline\FF\subseteq\overline J
=J^\star\otimes_\FF\overline\FF$ for some $n$. 
Tensoring with $\overline\FF$ preserves inclusions between $\FF$-vector spaces, hence $J^{\star}(n)\subseteq J^\star$ already over $\FF$.
\end{remark}

\section{Proof of Proposition~\ref{prop:cofinal}}\label{sec:cofinal}

The ideal $J_{\star}(r,p;m)$ and the number $\mu(p,r)$ were defined in Section~\ref{sec:notation}.

\begin{lemma}\label{lem:commutative}
Let $p\ge1$ and $r\ge2$. Then there exists $m\ge r$ such that $\Vd_m\in J_{\star}(r,p;m)$; if this inclusion holds for $m$, it holds for every $m'\ge m$.
\end{lemma}
\begin{proof}
Apply~\cite[Proposition~2.5]{PS26} --- the Nagpal--Snowden result~\cite[Proposition~2.6]{NS} reproduced there --- to $f=\Vd_r^p$ in $\FF[z_1,z_2,\ldots]$. 
The ideal generated by the orbit of $f$ under $\SG_\infty$ contains $c\Vd_n$ with $c\ne0$ for some $n$. 
Membership in the ideal is expressed by a finite sum; choose $m\ge n,r$ so that all variables of this sum belong to $z_1,\ldots,z_m$. 
The orbit of $\Vd_r^p$ under $\SG_m$ consists, up to sign, of $\Vd_s^p$ with $|s|=r$, hence $\Vd_n\in J_{\star}(r,p;m)$. Since $\Vd_m$ is divisible by $\Vd_n$, we get $\Vd_m\in J_{\star}(r,p;m)$.

For $m'\ge m$ the generators of $J_{\star}(r,p;m)$ belong to $J_{\star}(r,p;m')$, and $\Vd_{m'}$ is divisible by $\Vd_m$; hence $\Vd_{m'}\in J_{\star}(r,p;m')$.
\end{proof}

\begin{proof}[Proof of Proposition~\ref{prop:cofinal}]
Take $m\ge\mu(2q,r)$. Then
\[ \Vd_m=\sum_{|s|=r}\Vd_s^{2q}h_s,\qquad h_s\in\FF[z_1,\ldots,z_m].\]
For any $h\in\SLaur_m$ multiply this equality by $\Vd_m^3h$:
\[
 \Vd_m^4h=\sum_{|s|=r}f_s,\qquad
 f_s=\Vd_s^{2q}h_s\Vd_m^3h.
\]
Each $f_s$ is divisible by $\Vd_m^2$, so by Lemma~\ref{lem:swap} its positions can be permuted under $\Ord_m$ without changing the image. 
Move $s$ to the first $r$ positions; the resulting tensor is divisible by $\Vd_r^{2q}$. Expand the remaining Laurent polynomial as a finite sum of tensors separating the first $r$ variables from the rest.
The ordered image is a sum of right multiples of elements $\Ord_r(\Vd_r^{2q}g)\in J^\star(r,q)$.
Hence $\Ord_m(f_s)\in J^\star(r,q)$ for every $s$ and $\Sym(\Vd_m^4h)\in J^\star(r,q)$.
These elements generate $J^\star(m,2)$.
\end{proof}

\section{Proof of Proposition~\ref{Prop:2mm2}}\label{sec:std}
Proposition~\ref{Prop:2mm2} is a consequence of the following fact: for every $m\ge1$ both equalities hold,
\[
 \Span_\FF \std_{2m}(W,\ldots,W)=\Sym(\Vd_m^4\SLaur_m),
 \qquad J^\star(2m)=J^\star(m,2).
\]
The first identifies the space of values of $\std_{2m}$ with $\Sym(\Vd_m^4\SLaur_m)$; the second follows from the first by passing to the two-sided ideal generated by this space and using definition~\eqref{eq:defJ}. 
So it suffices to prove the first.
\begin{proof}
For any Lie algebra and elements $x_1,\ldots,x_{2m}$ the following exact equality holds:
\begin{equation}\label{eq:brackets}
 \std_{2m}(x_1,\ldots,x_{2m})=
 \Sym\left(\frac1{2^m}\sum_{\sigma\in \SG_{2m}}\Sgn(\sigma)
 \prod_{a=1}^m[x_{\sigma(2a-1)},x_{\sigma(2a)}]\right),
\end{equation}
where the product inside $\Sym$ is commutative. 
Expanding the ordered products of brackets gives $2^m \std_{2m}$. 
A permutation of whole two-element blocks has positive sign, so averaging over the orders of the blocks is precisely the PBW symmetrization.

For $x_i=f_i\Diff$ the image of the symmetric tensor inside $\Sym$, under the identification $\SA^m(W)\cong\SLaur_m$, equals
\[
 d_f=\Det\bigl(f_i(z_1),f_i'(z_1),\ldots,f_i(z_m),f_i'(z_m)\bigr)_{i=1}^{2m}.
\]
Here the determinant is the ordinary one, with entries in the commutative ring $\Laur_m$.
This follows from expanding the determinant along pairs of columns: each pair gives $f_if_j'-f_i'f_j$.
The same construction with paired columns for arbitrary families of functions is used by de Bruijn~\cite[\S7, pp.~144--145]{deBruijn}; in our case the second family consists of first derivatives.
Set $a_f(v)=\Det(f_i(v_j))_{i,j=1}^{2m}$.
An alternating Laurent polynomial is divisible by the Vandermonde with symmetric quotient, so $a_f=\Vd_{2m}(v)h_f(v)$. 
Introduce $m$ independent infinitesimals of first order, that is, pass to the ring
\[
 \Laur_m[\varepsilon_1,\ldots,\varepsilon_m]/
 (\varepsilon_1^2,\ldots,\varepsilon_m^2).
\]
Thus $\varepsilon_a^2=0$.  
Substitute $v_{2a-1}=z_a$, $v_{2a}=z_a+\varepsilon_a$. 
Since $z_a$ is invertible, the element $z_a+\varepsilon_a$ is also invertible, and for any Laurent polynomial
\[
 f_i(z_a+\varepsilon_a)=f_i(z_a)+\varepsilon_a f_i'(z_a).
\]
Subtract column $2a-1$ from each column $2a$.
By multilinearity of the determinant we obtain
\[
 a_f(z_1,z_1+\varepsilon_1,\ldots,z_m,z_m+\varepsilon_m)
 =\left(\prod_{a=1}^m\varepsilon_a\right)d_f.
\]
Now consider the Vandermonde. 
The difference inside pair $a$ equals $\varepsilon_a$. 
To every two distinct pairs $a<b$ there correspond four cross differences:
\[
 z_b-z_a,\quad z_b-z_a+\varepsilon_b,\quad
 z_b-z_a-\varepsilon_a,\quad
 z_b-z_a+\varepsilon_b-\varepsilon_a.
\]
The product of the intrapair differences already gives the factor $\prod_a\varepsilon_a$. 
Its product with any further infinitesimal is zero. 
Therefore only the infinitesimal-free parts survive in the cross differences and in $h_f$, and each pair $a<b$ contributes $(z_b-z_a)^4$. 
Consequently,
\[
 a_f(z_1,z_1+\varepsilon_1,\ldots,z_m,z_m+\varepsilon_m)
 =\left(\prod_{a=1}^m\varepsilon_a\right)
 \Vd_m^4h_f(z_1,z_1,\ldots,z_m,z_m).
\]
Comparing coefficients of $\varepsilon_1\cdots\varepsilon_m$ yields
\begin{equation}\label{eq:confluence}
 d_f=\Vd_m^4h_f(z_1,z_1,\ldots,z_m,z_m).
\end{equation}
Here one compares coefficients in the free $\Laur_m$-module with basis $\prod_{a\in s}\varepsilon_a$, $s\subseteq\{1,\ldots,m\}$; no division by a nilpotent product is performed.

Alternants $a_f$ with monomial $f_i$ span the whole space of alternating Laurent polynomials, so the $h_f$ span $\SLaur_{2m}$. 
The homomorphism
\[
 \SLaur_{2m}\longrightarrow \SLaur_m,\quad
 h\longmapsto h(z_1,z_1,\ldots,z_m,z_m)
\]
is surjective: positive and negative power sums go to twice the corresponding sums; Newton's formulas give all elementary symmetric functions and the inverse of $z_1\cdots z_m$. Hence \eqref{eq:confluence}
generates $\Vd_m^4\SLaur_m$.
\end{proof}

\section{Proof of Theorem~\ref{thm:main}}\label{sec:main-proof}
In this section the field $\FF$ is assumed to be algebraically closed (see Remark~\ref{rem:descent}); the derivation of the theorem from the propositions is given at the end of the section.
We use the submodule theorem and the construction of the distinguishing element from~\cite[Theorem~4.5 and the proof of Proposition~4.4]{FKBK}. 
First we state the submodule theorem in the form we need.

\begin{theorem}[{\cite[Theorem~4.5]{FKBK}~for~$\lambda=-1$}]
\label{thm:external}
Every nonzero $W$-submodule of $\SA^r(W)$ contains $\Mul_{\Vd_r^{2q}}\SA^r(W)$ for some $q\ge0$.
\end{theorem}

We shall also need the following lemma, derived from the same paper.
\begin{lemma}[{A consequence of the proof of~\cite[Proposition~4.4]{FKBK}}]
\label{lem:extract}
For every $r\ge1$ there exists $q_r\in\Ue(W)$ whose action on the symmetric powers of the adjoint module satisfies
\begin{equation}\label{eq:qraction}
 q_r|_{\SA^d(W)}=0\ (d<r),\qquad q_r|_{\SA^r(W)}=c_r\,\Mul_{\Vd_r^{8(r+1)}}, \quad c_r=(-4)^r r!\ne0.
\end{equation}
\end{lemma}

\begin{proof}
Order the variables as $x_1,\ldots,x_r,y_1,\ldots,y_r$ and set
\begin{equation}\label{eq:fkbkpoly}
 F=\prod_t(x_t-y_t)^2 \prod_{t\ne t'}(x_t-y_{t'})^{2r+2} \prod_{t<t'}(x_t-x_{t'})^{2r+2}(y_t-y_{t'})^{2r+2}.
\end{equation}
Set $q_r=\Ord_{2r}(F)$. 
This is precisely the element constructed in the proof of~\cite[Proposition~4.4]{FKBK} for $H=1$ (equivalently, $f=r!$). 
Its action on $\SA^r(W)$ is given by the last displayed formula of that proof with $\lambda=-1$.

The same argument also gives the vanishing on $\SA^d(W)$ for $d<r$:
by~\cite[Lemma~2.4(c) and Section~4.2]{FKBK}, a nonzero contribution would require the images of $x_1,\ldots,x_r$ under the map $\iota$ from
the $2r$ auxiliary variables to the $d$ tensor positions to be pairwise distinct, which is impossible for $d<r$.
\end{proof}
\subsection{Completing the proof}
\begin{proof}[Proof of Proposition~\ref{prop:ideal-extraction}]
If $J^\star\cap\FF\ne0$, then $J^\star=\Ue$, and the assertion is obvious.
Let $J^\star\cap\FF=0$. Choose $0\ne v\in J^\star$; then the PBW degree of $v$ is positive, say equal to $r$. 
Write $v=\sum_{d=0}^r\Sym(f_d)$ with $f_r\ne0$.
Equivariance of PBW and Lemma~\ref{lem:extract} yield
\begin{equation}\label{eq:extract}
 q_r\cdot_{\Ad}v=c_r\Sym(\Vd_r^{8(r+1)}f_r)\in J^\star.
\end{equation}
Hence $\{f\in \SA^r(W):\Sym(f)\in J^\star\}$ is a nonzero $W$-submodule. 
Theorem~\ref{thm:external} gives the required discriminant submodule; passing to the generated two-sided ideal completes the proof.
\end{proof}

\emph{Proof of Theorem~\ref{thm:main}.} Let $J^\star\ne0$. 
By Proposition~\ref{prop:ideal-extraction}, $J^\star$ contains $J^\star(r,q)$ for some $r\ge1$, $q\ge0$. If $q=0$, replace $q$ by $1$: since $\Vd_r^2\SLaur_r\subseteq\SLaur_r$, we have
$J^\star(r,1)\subseteq J^\star(r,0)\subseteq J^\star$. 
If $r=1$, then $\Vd_1=1$, $\SLaur_1=\Laur_1$, and $\Ord_1$ maps $f$ to $f\Diff$, so
$J^\star(1,q)=(W)=J^\star(1)$, and the assertion is obvious. 
Let $r\ge2$. 
Choose $m$ by Proposition~\ref{prop:cofinal}; then by Proposition~\ref{Prop:2mm2}
\[
 J^\star(2m)=J^\star(m,2)\subseteq J^\star(r,q)\subseteq J^\star ,
\]
that is, $J^\star$ contains $J^\star(n)$ with $n=2m$.

This proves the theorem for an algebraically closed field; by Remark~\ref{rem:descent} it holds in general as well.

\section{Acknowledgements}
I thank V. Yu. Gubarev, A.~Ya.~Kanel-Belov, S.~J.~Sierra, A.~S.~Khoroshkin and P.~I.~Etingof for useful discussions. 
The text was prepared in the ReasLab system (AI); this preparation includes, in particular, verification of the statements of the paper and the proof of auxiliary lemmas. 
The final version was polished using OpenAI's ChatGPT (GPT-6.2). 
The author has checked the mathematical arguments and takes full responsibility for the final version of the manuscript. 

I am grateful to P.~I.~Etingof for sending me an alternative proof of the main statement of the paper, obtained by Astra 6-2 (a version of ChatGPT by OpenAI).

\bibliographystyle{amsalpha}
\bibliography{bib}

@article{AL,
  AUTHOR       = {Amitsur, S. A. and Levitzki, J.},
  TITLE        = {Minimal identities for algebras},
  JOURNAL      = {Proc. Amer. Math. Soc.},
  VOLUME       = {1},
  YEAR         = {1950},
  PAGES        = {449--463},
  DOI          = {10.1090/s0002-9939-1950-0036751-9},
}

@article{Kemer,
  AUTHOR       = {Kemer, A. R.},
  TITLE        = {Finite basability of identities of associative algebras},
  JOURNAL      = {Algebra i Logika},
  VOLUME       = {26},
  YEAR         = {1987},
  PAGES        = {597--641},
}

@article{Belov,
  AUTHOR       = {Belov, A. Ya.},
  TITLE        = {Counterexamples to the {Specht} problem},
  JOURNAL      = {Sb. Math.},
  VOLUME       = {191},
  NUMBER       = {3},
  YEAR         = {2000},
  PAGES        = {329--340},
  DOI          = {10.1070/sm2000v191n03abeh000460},
}

@article{Grishin,
  AUTHOR       = {Grishin, A. V.},
  TITLE        = {The variety of associative rings is not a {Specht} variety},
  JOURNAL      = {Russian Math. Surveys},
  VOLUME       = {54},
  NUMBER       = {5},
  YEAR         = {1999},
  PAGES        = {1025--1026},
  DOI          = {10.1070/rm1999v054n05abeh000209},
}

@article{Drensky,
  AUTHOR       = {Drensky, V.},
  TITLE        = {Weak polynomial identities and their applications},
  JOURNAL      = {Comm. Math.},
  VOLUME       = {29},
  YEAR         = {2021},
  PAGES        = {291--324},
  DOI          = {10.2478/cm-2021-0022},
}

@article{SW14,
  AUTHOR       = {Sierra, S. J. and Walton, C. J.},
  TITLE        = {The universal enveloping algebra of the {Witt} algebra is not noetherian},
  JOURNAL      = {Adv. Math.},
  VOLUME       = {262},
  YEAR         = {2014},
  PAGES        = {239--260},
  DOI          = {10.1016/j.aim.2014.05.007},
}

@article{PS20,
  AUTHOR       = {Petukhov, A. V. and Sierra, S. J.},
  TITLE        = {Ideals in the enveloping algebra of the positive {Witt} algebra},
  JOURNAL      = {Algebr. Represent. Theory},
  VOLUME       = {23},
  NUMBER       = {4},
  YEAR         = {2020},
  PAGES        = {1569--1599},
  DOI          = {10.1007/s10468-019-09896-2},
}

@article{SS17,
  AUTHOR       = {Sierra, S. J. and {\v S}penko, {\v S}.},
  TITLE        = {Generalised {Witt} algebras and idealizers},
  JOURNAL      = {J. Algebra},
  VOLUME       = {483},
  YEAR         = {2017},
  PAGES        = {415--428},
  DOI          = {10.1016/j.jalgebra.2017.03.042},
}

@article{SW16,
  AUTHOR       = {Sierra, S. J. and Walton, C. J.},
  TITLE        = {Maps from the enveloping algebra of the positive {Witt} algebra to regular algebras},
  JOURNAL      = {Pacific J. Math.},
  VOLUME       = {284},
  NUMBER       = {2},
  YEAR         = {2016},
  PAGES        = {475--509},
  DOI          = {10.2140/pjm.2016.284.475},
}

@article{PS23,
  AUTHOR       = {Petukhov, A. V. and Sierra, S. J.},
  TITLE        = {The {Poisson} spectrum of the symmetric algebra of the {Virasoro} algebra},
  JOURNAL      = {Compos. Math.},
  VOLUME       = {159},
  NUMBER       = {5},
  YEAR         = {2023},
  PAGES        = {933--984},
  DOI          = {10.1112/s0010437x23007030},
}

@misc{PS26,
  AUTHOR       = {Petukhov, A. V. and Sierra, S. J.},
  TITLE        = {Ideals in enveloping algebras of loop algebras},
  YEAR         = {2026},
  EPRINT       = {2610.22040},
  EPRINTTYPE   = {arxiv},
 NOTE         = {},
}

@article{BS25,
  AUTHOR       = {Biswal, R. and Sierra, S. J.},
  TITLE        = {Ideals in enveloping algebras of affine {Kac--Moody} algebras},
  JOURNAL      = {Algebra Number Theory},
  VOLUME       = {19},
  NUMBER       = {6},
  YEAR         = {2025},
  PAGES        = {1199--1230},
  DOI          = {10.2140/ant.2025.19.1199},
}

@article{IS20,
  AUTHOR       = {Iyudu, N. K. and Sierra, S. J.},
  TITLE        = {Enveloping algebras with just infinite {Gelfand--Kirillov} dimension},
  JOURNAL      = {Ark. Mat.},
  VOLUME       = {58},
  NUMBER       = {2},
  YEAR         = {2020},
  PAGES        = {285--306},
  DOI          = {10.4310/arkiv.2020.v58.n2.a4},
}

@misc{BB24,
  AUTHOR       = {Bell, J. and Buzaglo, L.},
  TITLE        = {Enveloping algebras of derivations of commutative and noncommutative algebras},
  YEAR         = {2024},
  EPRINT       = {2411.17972},
  EPRINTTYPE   = {arxiv},
}

@misc{Buz21,
  AUTHOR       = {Buzaglo, L.},
  TITLE        = {Enveloping algebras of {Krichever--Novikov} algebras are not noetherian},
  YEAR         = {2021},
  EPRINT       = {2112.08828},
  EPRINTTYPE   = {arxiv},
}

@misc{Ph25,
  AUTHOR       = {Pham, T. A.},
  TITLE        = {The orbit method for the {Virasoro} algebra},
  YEAR         = {2025},
  EPRINT       = {2504.14670},
  EPRINTTYPE   = {arxiv},
}

@misc{PhT25,
  AUTHOR       = {Pham, T. A. and Timmins, J.},
  TITLE        = {The kernel and image of orbit homomorphisms for the {Witt} algebra},
  YEAR         = {2025},
  EPRINT       = {2510.00756},
  EPRINTTYPE   = {arxiv},
}

@misc{Ph26,
  AUTHOR       = {Pham, T. A.},
  TITLE        = {Ideals of homomorphic images of the enveloping algebra of the {Witt} algebra},
  YEAR         = {2026},
  EPRINT       = {2610.01913},
  EPRINTTYPE   = {arxiv},
}

@misc{BCCA,
  AUTHOR       = {Buzaglo, L. and He, X. and Pham, T. A. and Tan, H. and Vishwa, G. S. and Zhao, K.},
  TITLE        = {On the boundary {Carrollian} conformal algebra},
  YEAR         = {2025},
  EPRINT       = {2508.21603},
  EPRINTTYPE   = {arxiv},
}

@misc{PhT26,
  AUTHOR       = {Pham, T. A. and Tan, H.},
  TITLE        = {Nonzero central quotients of the {Virasoro} enveloping algebra are simple},
  YEAR         = {2026},
  EPRINT       = {2611.33310},
  EPRINTTYPE   = {arxiv},
}

@article{Pet26,
  AUTHOR       = {Petukhov, A. V.},
  TITLE        = {\iflanguage{russian}{Эффект стабилизации и счётная отделимость для ассоциативных алгебр}{The stabilization effect and countable separability for associative algebras}},
  JOURNAL      = {\iflanguage{russian}{Матем. сб.}{Mat. Sb.}},
  VOLUME       = {217},
  NUMBER       = {11},
  YEAR         = {2026},
  PAGES        = {88--96},
  DOI          = {10.4213/sm10466},
}

@misc{FKBK,
  author = {B. Feigin and A. Kanel-Belov and A. Khoroshkin},
  title = {On {Noetherianity} of tensor modules and
           homology of subalgebras of vector fields},
  year = {2026},
  note = {arXiv:2211.08510v4},
  url = {https://arxiv.org/abs/2211.08510v4}
}

@misc{NS,
  AUTHOR       = {Nagpal, R. and Snowden, A.},
  TITLE        = {Symmetric subvarieties of infinite affine space},
  YEAR         = {2020},
  EPRINT       = {2011.09009},
  EPRINTTYPE   = {arxiv},
  NOTE         = {\iflanguage{russian}{Использовано предложение~2.6 в версии, цитируемой в~\cite{PS26}}{Proposition~2.6 in the version cited in~\cite{PS26}}},
}

@misc{SST22,
  AUTHOR       = {Sam, S. V. and Snowden, A. and Tosteson, P.},
  TITLE        = {Polynomial representations of the {Witt} {Lie} algebra},
  YEAR         = {2022},
  EPRINT       = {2210.00399},
  EPRINTTYPE   = {arxiv},
}

@article{deBruijn,
  AUTHOR       = {de Bruijn, N. G.},
  TITLE        = {On some multiple integrals involving determinants},
  JOURNAL      = {J. Indian Math. Soc. (N.S.)},
  VOLUME       = {19},
  YEAR         = {1955},
  PAGES        = {133--151},
  DOI          = {10.18311/jims/1955/17010},
}

@article{DotsenkoLopatin,
  AUTHOR       = {Dotsenko, V. and Lopatin, A.},
  TITLE        = {Young's lattice, invariant ideals, and weak identities},
  JOURNAL      = {arXiv preprint arXiv:2610.36638},
  YEAR         = {2026},
  DOI          = {10.48550/arXiv.2610.36638},
}
\end{document}